\documentclass[11pt]{article}
\usepackage{amsmath,amssymb,amsthm}
\usepackage[margin=1in]{geometry}
\usepackage{hyperref}

\newtheorem{theorem}{Theorem}
\newtheorem{lemma}[theorem]{Lemma}
\newtheorem{proposition}[theorem]{Proposition}

\newcommand{\unitdisk}{\mathbb D}
\newcommand{\Rea}{\operatorname{Re}}
\newtheorem{remark}{Remark}

\title{A Positive Answer to Miller's Quadratic Refinement of Sendov's Conjecture}
\author{}
\date{}

\begin{document}

\author{Jorge A. Borrego-Morell\\
\small Universidade Federal do Rio de Janeiro (UFRJ)\\
\small Campus Duque de Caxias Professor Geraldo Cidade\\
\small Rodovia Washington Luiz, 19593, km 104.5\\
\small Santa Cruz da Serra, Duque de Caxias, RJ 25240-005, Brazil\\
\small Corresponding author:
\href{mailto:jborrego@caxias.ufrj.br}{\texttt{jborrego@caxias.ufrj.br}}\\
\small ORCID: \href{https://orcid.org/0000-0001-8871-2739}
{0000-0001-8871-2739}}

\date{}
\maketitle

\begin{abstract}

Let \(r(a)\) denote the supremum of the distance from a prescribed zero \(a\in[0,1]\) to the nearest critical point, taken over all complex polynomials of degree at least two whose zeros lie in the closed unit disk. Recently, Miller conjectured the existence of a universal constant \(c>0\) such that
\[
r(a)\leq1-ca(1-a),\qquad a\in[0,1].
\]
In this paper, we give a positive answer to this conjecture. Our approach combines weak convergence of normalized zero and critical-point counting measures, the Grace–Walsh–Szegő coincidence theorem, local holomorphic parametrizations, and an exact expansion involving elementary symmetric functions. In particular, we establish a uniform positive gap on compact subintervals of \((0,1)\) and prove the endpoint estimates
\[
\liminf_{a\downarrow0}\frac{1-r(a)}{a}\geq\frac12,
\qquad
\liminf_{a\uparrow1}\frac{1-r(a)}{1-a}>0.
\]
These results establish Miller's quadratic refinement uniformly over all polynomial degrees, leaving open the determination of the optimal constant.

\end{abstract}



\section{Introduction}

The localization of the critical points of a complex polynomial in
terms of its zeros is a central problem in the geometric theory of
polynomials. Sendov's conjecture, formulated in 1958, asserts that if
all the zeros of a polynomial of degree $n\geq2$ lie in the closed
unit disk, then each zero has a critical point at distance at most
one. The asymptotic theory developed by Tao~\cite{Tao2022}
established the conjecture for all sufficiently large degrees.
The conjecture was subsequently resolved in arbitrary degree by
Mazur~\cite{Mazur2026} through a computer-assisted proof accompanied
by a Lean formalization. Tao~\cite{Tao2026Digest} provided a
streamlined exposition of Mazur's argument, and
Borrego-Morell~\cite{BorregoMorell2026} subsequently presented an
elementary proof via the polar--origin inequalities. In view of
these developments, it is natural to investigate sharp quantitative
refinements and the structure of configurations that asymptotically
attain the Sendov bound.

Let \(\mathcal P_n(a)\) denote the family of monic polynomials of degree \(n\geq2\) whose zeros lie in the closed unit disk and having a prescribed zero \(a\in[0,1]\). Define
\[
\rho_a(P)=\min_{P'(w)=0}|w-a|,
\]
and introduce the Sendov functions
\[
r_n(a)=\max_{P\in\mathcal P_n(a)}\rho_a(P),
\qquad
r(a)=\sup_{n\geq2}r_n(a).
\]
In this notation, the Sendov theorem asserts that \(r(a)\leq1\). Furthermore, the sharp estimate at the origin of Bojanov,
Rahman and Szynal~\cite[Lemma~4]{BojanovRahmanSzynal1985},
together with Rubinstein's boundary theorem~\cite[Theorem~1]{Rubinstein1968},
yields the endpoint identities
\[
r_n(0)=n^{-1/(n-1)},\qquad r_n(1)=1.
\]
Consequently, $r(0)=r(1)=1$.

Motivated by these endpoint values, Miller (2025) proposed a quadratic refinement of Sendov's conjecture, asserting the existence of a universal constant \(c>0\) such that
\[
r(a)\leq1-ca(1-a),\qquad a\in[0,1].
\]
Although Miller established this inequality for several special classes of polynomials and obtained positive estimates near the unit circle for each fixed degree, the existence of a coefficient independent of the degree remained unresolved.

The main purpose of the present paper is to establish Miller's
conjecture. Our argument proceeds by contradiction, examining
sequences of polynomials of increasing degree for which the
normalized deficit
\[
\frac{1-\rho_a(P)}{a(1-a)}
\]
tends to zero. We first establish a degree-uniform gap on compact
subintervals of $(0,1)$, reducing the problem to the two endpoint
regimes. The analysis near the origin employs weak convergence
of counting measures and local holomorphic parametrizations,
whereas the analysis near the unit circle is inspired by the
estimates underlying the recent polar--origin proof of Sendov's
conjecture by Borrego-Morell~\cite{BorregoMorell2026}.
More precisely, we adapt the reciprocal critical-point coordinates
and the origin-integral formulation developed therein. An exact
expansion in elementary symmetric functions, combined with
Maclaurin's inequality, yields uniform estimates for the first
two critical-point moments, with error terms controlled by the
moments themselves rather than by the degree alone.
These estimates are decisive in establishing the desired
quadratic refinement.

Together, these results establish the existence of a strictly positive universal coefficient in Miller's quadratic refinement.

The remainder of the paper is organized as follows.
Section~\ref{sec:statement} presents the main result.
Section~\ref{sec:limiting-measures} establishes two preliminary
results concerning the limiting distribution of zeros and
critical points. Section~\ref{sec:endpoints} treats the regimes
$a\downarrow0$ and $a\uparrow1$ in separate subsections,
establishing the required degree-uniform endpoint estimates.
Finally, Section~\ref{sec:main-proof} combines these results
to complete the proof of Theorem~\ref{thm:miller-positive}.

\section{Statement of the result}
\label{sec:statement}

For $n\geq2$ and $a\in[0,1]$, let $\mathcal P_n(a)$ denote the family of
monic polynomials of degree $n$ having a zero at $a$ and all their zeros
in $\overline{\unitdisk}$. Set
\[
  \rho_a(P)=\min_{P'(w)=0}|w-a|,\qquad
  r_n(a)=\max_{P\in\mathcal P_n(a)}\rho_a(P),\qquad
  r(a)=\sup_{n\geq2}r_n(a).
\]
By compactness of the admissible zero configurations and continuous
dependence of the critical points, the maximum exists and $r_n$ is
continuous on $[0,1]$ for each fixed $n$.  

Miller~\cite[Conjecture~1]{Miller2025Seeking} asks whether a constant
$c>0$, independent of both $a$ and $n$, can satisfy
$r(a)\leq1-ca(1-a)$ on $[0,1]$. We prove the existence of such a constant.

\begin{theorem}[Miller's quadratic refinement]
\label{thm:miller-positive}
There exists an absolute constant $c>0$ such that
\[
  r_n(a)\leq1-ca(1-a)
         \qquad(n\geq2,\ 0\leq a\leq1).
\]
Consequently, $r(a)\leq1-ca(1-a)$ on $[0,1]$.
\end{theorem}

We use the established strict interior Sendov inequality
$r_n(a)<1$ for each fixed $n$ and $0\leq a<1$
\cite{BorregoMorell2026,Tao2026Digest}, as well as Miller's
fixed-degree estimate~\cite[Theorem~6]{Miller2025Seeking}:
\begin{equation}
\label{eq:fixed-degree-bound}
  r_n(a)\leq1-\frac3{10}a(1-a)
  \quad\text{for $a$ sufficiently close to $1$, with $n$ fixed.}
\end{equation}
The remaining issue is to exclude a sequence of increasingly large
degrees for which the deficit $1-\rho_a(P)$ is $o(a(1-a))$. This will be
done separately in the interior and at both endpoints. In particular,
the proof does not require a degree-dependent restriction on how rapidly
$a$ approaches $0$ or $1$.

\section{Two limiting-measure observations}
\label{sec:limiting-measures}

Consider a sequence of monic polynomials $P_n$ of degrees $n\to\infty$
(not necessarily through every integer), whose zeros
$\lambda_{n,1},\ldots,\lambda_{n,n}$ lie in $\overline{\unitdisk}$. Write
$m=n-1$ and denote the critical points, counted with multiplicity, by
$w_{n,1},\ldots,w_{n,m}$. By Gauss--Lucas these also lie in
$\overline{\unitdisk}$. Define their normalized counting measures by
\[
  \mu_n=\frac1n\sum_{j=1}^n\delta_{\lambda_{n,j}},\qquad
  \nu_n=\frac1m\sum_{j=1}^m\delta_{w_{n,j}}.
\]
On passing to a subsequence, we may suppose $\mu_{n_k}\Rightarrow\mu$ and
$\nu_{n_k}\Rightarrow\nu$ weakly. The following moment identity is a standard
ingredient in the asymptotic analysis of Sendov's problem
\cite{Tao2022}.

\begin{lemma}[Matching moments]\label{lem:moments}
For every integer $j\geq0$,
\[
  \int w^j\,d\mu(w)=\int w^j\,d\nu(w).
\]
\end{lemma}

 \begin{proof}
For $j\geq1$, the assertion follows from
\cite[p.~362, Eq.~(2.5)]{Tao2022}.
The case $j=0$ is immediate since $\mu$ and $\nu$
are probability measures.
\end{proof}

The following result is an asymptotic stability version of
the limiting-measure assertions in
\cite[Theorem~1.10(ii) and Remark~2.1]{Tao2022},
adapted to sequences for which the Sendov distances merely
converge to one.

\begin{lemma}[Positive distinguished-zero limit]\label{lem:positive-limit}
Suppose $P_n\in\mathcal P_n(a_n)$, $n\to\infty$, $a_n\to a_*\in(0,1]$,
and $\rho_{a_n}(P_n)\to1$. Then $a_*=1$. Moreover, every subsequential
weak limit of the critical-point measures is $\delta_0$.
\end{lemma}

\begin{proof}
Fix $b\in(0,a_*)$. For all sufficiently large $n$ and every critical
point $w$ of $P_n$, we have
\[
\begin{aligned}
|a_n-w|^2-|b-w|^2
&=\left(1-\frac{b}{a_n}\right)(|a_n-w|^2-|w|^2)+b(a_n-b)\\
&\geq\left(1-\frac{b}{a_n}\right)
       \bigl(\rho_{a_n}(P_n)^2-1\bigr)+b(a_n-b).
\end{aligned}
\]
Since the right-hand side converges to $b(a_*-b)>0$,
the difference is uniformly bounded below by a positive constant.  Since $|a_n-w|\leq2$ and
$|a_n-w|\geq\rho_{a_n}(P_n)\to1$, there exist a neighborhood $U$ of
$b$ and $q<1$ such that, uniformly for $z\in U$ and all critical points,
\begin{equation}
\label{eq:contraction-ratios}
  \left|\frac{z-w}{a_n-w}\right|\leq q.
\end{equation}
We may assume $U\subset\unitdisk$ has positive distance from $a_*$. Set
$u_j=(z-w_{n,j})/(a_n-w_{n,j})$. Since $\rho_{a_n}(P_n)\to1$, we have $P_n'(a_n)\neq0$ for all
sufficiently large $n$. Parametrizing the segment joining $a_n$
to $z$ by $\zeta(t)=a_n+t(z-a_n)$, $0\leq t\leq1$, and using
$P_n(a_n)=0$, we obtain
\[
    P_n(z)=(z-a_n)\int_0^1
    P_n'\bigl(a_n+t(z-a_n)\bigr)\,dt.
\]
On the other hand, the factorization of $P_n'$ gives
\[
\begin{aligned}
\frac{P_n'\bigl(a_n+t(z-a_n)\bigr)}{P_n'(a_n)}
&=\prod_{j=1}^m
\frac{(1-t)(a_n-w_{n,j})+t(z-w_{n,j})}{a_n-w_{n,j}}\\
&=\prod_{j=1}^m(1-t+tu_j),
\end{aligned}
\]
where $u_j=(z-w_{n,j})/(a_n-w_{n,j})$. Consequently,
\begin{equation}
\label{eq:antiderivative}
    \frac{P_n(z)}{(z-a_n)P_n'(a_n)}
    =\int_0^1\prod_{j=1}^m(1-t+tu_j)\,dt.
\end{equation}

The right-hand side is a symmetric multiaffine polynomial in the
$u_j$. The Grace--Walsh--Szeg\H{o} coincidence theorem
\cite[Proposition~1]{BrandenWagner2009}, applied to the closed disk of radius
$q$, gives a point $u$ with $|u|\leq q$ for which the integral equals
\[
  \int_0^1(1-t+tu)^m\,dt
  =\frac{1-u^n}{n(1-u)}.
\]
Consequently,
\begin{equation}
\label{eq:value-lower}
  |P_n(z)|\geq
  |z-a_n|\frac{|P_n'(a_n)|}{n}\frac{1-q^n}{1+q},\qquad z\in U.
\end{equation}
Because $|P_n'(a_n)|/n=\prod_j|a_n-w_{n,j}|\geq
\rho_{a_n}(P_n)^m$, this implies $\liminf |P_n(b)|^{1/n}\geq1$.
On the other hand, using the factorization of $P_n$ at its zeros,
\[
  \frac1n\log|P_n(b)|
  \leq \int\log(b+|w|)\,d\mu_n(w).
\]
Passing to the limit gives $\int\log(b+|w|)\,d\mu(w)\geq0$ for every
$b\in(0,a_*)$. Applying monotone convergence to
$\log 2-\log(b+|w|)$ as $b\downarrow0$ yields
$\int\log|w|\,d\mu(w)\geq0$. Since $|w|\leq1$, it follows that
$\mu$ is supported on the unit circle.

From~\eqref{eq:contraction-ratios} and~\eqref{eq:value-lower},
\[
  |G_{\mu_n}(z)|=\left|\frac{P_n'(z)}{nP_n(z)}\right|
  \leq \frac{(1+q)q^m}{|z-a_n|(1-q^n)}\longrightarrow0
\]
locally uniformly on $U$. In particular, $P_n$ has no zeros in $U$
for large $n$, so its Cauchy transforms converge there to $G_\mu$
by weak convergence, locally away from the boundary of $U$.
Thus $G_\mu=0$ on $U$ and, by analyticity, throughout $\unitdisk$.
The power series of $G_\mu$ in $\unitdisk$ shows that all its nonconstant
Fourier moments vanish. Hence $\mu$ is the uniform measure on the
unit circle. Lemma~\ref{lem:moments} implies
\begin{equation}
\label{eq:zero-moments}
  \int w^j\,d\nu(w)=0,\qquad j\geq1.
\end{equation}
Furthermore,
\[
  \operatorname{supp}\nu\subset
  S_*:=\{w: |w|\leq1,\ |w-a_*|\geq1\}.
\]

If $a_*<1$, the complement of $S_*$ is the connected open set
$\{|z|>1\}\cup\{|z-a_*|<1\}$ and contains $0$. By
\eqref{eq:zero-moments}, $zG_\nu(z)=1$ for $|z|>1$. The identity
theorem extends this equality throughout the complement of $S_*$,
contradicting its value at $0$.

If $a_*=1$, for $0<t<1$ the power series of $\log(1-tw)$ and
\eqref{eq:zero-moments} give
$\int\log|1-tw|\,d\nu(w)=0$. On $S_*$ the functions
$\log|1-tw|$ converge uniformly as $t\uparrow1$, because there
$|1-w|\geq1$. Thus $\int\log|1-w|\,d\nu(w)=0$. The integrand is
nonnegative on $S_*$, so $|1-w|=1$ holds $\nu$-almost surely.
On this circle $|w|^2=2\Rea w$, and the first moment in
\eqref{eq:zero-moments} shows $\int|w|^2\,d\nu=0$. Hence
$\nu=\delta_0$. The argument applies to every convergent subsequence.
\end{proof}

In particular, Lemma~\ref{lem:positive-limit} recovers the
degree-uniform gap on compact subintervals of $(0,1)$. Its second
conclusion will also be needed in the analysis near the unit circle.

\section{Uniform endpoint estimates}
\label{sec:endpoints}

\subsection{The endpoint $a=0$}

\begin{proposition}[Uniform linear gap at the origin]
\label{prop:origin}
One has
\[
  \liminf_{a\downarrow0}\frac{1-r(a)}{a}\geq\frac12.
\]
\end{proposition}

\begin{proof}
Suppose otherwise. There exist $0\leq\gamma<1/2$, $a_n\downarrow0$
and $P_n\in\mathcal P_n(a_n)$ for which, on writing
$d_n=1-\rho_{a_n}(P_n)$,
\begin{equation}
\label{eq:small-origin-deficit}
  0\leq d_n\leq\gamma a_n.
\end{equation}
Indeed, one may choose a number strictly between the postulated
liminf and $\gamma<1/2$, and approximate the supremum defining
$r(a)$ with an error $o(a)$. The degrees must tend to infinity along a subsequence:
otherwise continuity of $r_n$ and $r_n(0)<1$ for each fixed degree
give an immediate contradiction.

Since every critical point $w$ satisfies $|w|\leq1$ and
$|a_n-w|\geq1-d_n$, the triangle inequality gives
\[
  |w|\geq1-d_n-a_n\longrightarrow1.
\]
Moreover,
\[
  2a_n\Rea w
  =a_n^2+|w|^2-|a_n-w|^2
  \leq a_n^2+1-(1-d_n)^2
  =a_n^2+2d_n-d_n^2.
\]
Thus, using $d_n\leq\gamma a_n$, we obtain
\[
  \Rea w\leq\frac{a_n^2+2d_n-d_n^2}{2a_n}
  \leq\gamma+\frac{a_n}{2}=\gamma+o(1).
\]

Both estimates hold uniformly in the critical points. Passing to
a common subsequence and retaining the original notation, we may
assume that $\mu_n\Rightarrow\mu$ and $\nu_n\Rightarrow\nu$.
The preceding estimates imply that
\[
  \operatorname{supp}\nu\subseteq C_\gamma,
  \qquad
  C_\gamma:=\{w:|w|=1,\ \Rea w\leq\gamma\}.
\]

To establish the same support restriction for $\mu$, let $h$ be
the harmonic extension to the closed disk of the continuous boundary
function $\max\{0,\Rea w-\gamma\}$. Since its boundary values are
nonnegative and not identically zero, the strong minimum principle
implies that $h$ is strictly positive in the open disk.
Consequently,
\[
  h\geq0\quad\text{on }\overline{\unitdisk},
  \qquad
  h^{-1}(0)=C_\gamma.
\]
By uniformly approximating the boundary function by real
trigonometric polynomials and applying the maximum principle to
their harmonic extensions, we obtain a sequence of harmonic
polynomials converging uniformly to $h$ on the closed disk.
Since each such polynomial is the real part of a complex
polynomial, Lemma~\ref{lem:moments} yields
\[
  \int h\,d\mu=\int h\,d\nu=0,
\]
where the last equality follows from the support restriction for
$\nu$. Since $\mu$ is a positive measure and $h\geq0$, for every
$\varepsilon>0$ we have
\[
  \varepsilon\,\mu(\{w:h(w)\geq\varepsilon\})
  \leq\int h\,d\mu=0.
\]
It follows that $\mu(\{h>0\})=0$, and hence
\[
  \operatorname{supp}\mu\subseteq C_\gamma.
\]

Both measures are therefore supported on the unit circle.
Since $w^{-k}=\overline{w^k}$ on the unit circle,
the matching complex moments given by Lemma~\ref{lem:moments}
imply
\[
  \int w^k\,d\mu(w)=\int w^k\,d\nu(w),
  \qquad k\in\mathbb Z.
\]
By the density of trigonometric polynomials in
$C(\partial\unitdisk)$, we conclude that $\mu=\nu$.

Fix $R\in(0,1)$. Since the critical points approach the unit
circle uniformly, we may discard finitely many indices so that
$|w_{n,j}|>R$ for every $j=1,\ldots,m$. Moreover,
$\operatorname{supp}\nu\subseteq C_\gamma\subseteq\partial\unitdisk$.
Thus, for $|z|<R$, the functions
\[
  \Phi_n(z)=\frac1m\sum_{j=1}^m
  \log\left(1-\frac{z}{w_{n,j}}\right),
  \qquad
  \Phi(z)=\int\log\left(1-\frac{z}{w}\right)d\nu(w)
\]
are well-defined and holomorphic, where the logarithm is
defined by the branch
\[
  \log(1-\zeta)=-\sum_{k=1}^{\infty}\frac{\zeta^k}{k},
  \qquad |\zeta|<1.
\]
In particular, $\Phi_n(0)=\Phi(0)=0$.
By weak convergence and the uniform separation of the critical
points from compact subsets of $\{|z|<R\}$, we have
$\Phi_n\to\Phi$ locally uniformly, together with all derivatives.
Moreover,
\begin{equation}
\label{eq:phase-identities}
  P_n'(z)=P_n'(0)e^{m\Phi_n(z)},\qquad
  |P_n'(c_n)|^{1/n}\longrightarrow1\quad(c_n\to0).
\end{equation}
The second assertion follows by factoring $P_n'$ and observing that
$|c_n-w_{n,j}|\to1$ uniformly in $j$.

For any sequence $z_n\to z$ with $|z_n|,|z|<R$, we also have
\begin{equation}
\label{eq:origin-potential-bound}
  \limsup_{n\to\infty}\frac1n\log|P_n(z_n)|
  \leq\int\log|z-w|\,d\mu(w)=\Rea\Phi(z).
\end{equation}
Indeed, choose $M>0$ such that $e^{-M}<1-R$ and define
\[
  K_M(\zeta,w)=\log\max\{|\zeta-w|,e^{-M}\}.
\]
By uniform continuity of $K_M$ on
$\{|\zeta|\leq R\}\times\overline{\unitdisk}$ and weak convergence,
\[
  \lim_{n\to\infty}\int K_M(z_n,w)\,d\mu_n(w)
  =\int K_M(z,w)\,d\mu(w).
\]
Since $\log|z_n-w|\leq K_M(z_n,w)$ and the truncation is
inactive on $\operatorname{supp}\mu$, where
$|z-w|\geq1-R>e^{-M}$, the desired inequality follows.
The equality in~\eqref{eq:origin-potential-bound} uses
$\mu=\nu$ and $|w|=1$ on their support.

Recall the following standard fact concerning the stability of
local holomorphic inverses. If $f_n\to f$ locally uniformly near
zero, $f'(0)\neq0$, and $b_n\to0$, then, for all sufficiently
large $n$, the maps $f_n(z)-f_n(b_n)$ admit local holomorphic
inverses $\psi_n$ defined on a common sufficiently small disk
centered at zero, with $\psi_n(0)=b_n$. These inverses converge
locally uniformly, together with their derivatives, to the
local inverse $\psi$ of $f(z)-f(0)$ satisfying $\psi(0)=0$.
To see this, choose a fixed disk on which $f_n'$ differs from
$f'(0)$ by less than $|f'(0)|/2$ for all sufficiently large $n$.
Integrating along segments proves injectivity and a uniform
positive lower bound for $|f_n(z)-f_n(b_n)|$ on the boundary
of the disk. The existence and convergence of the inverses
follow from Rouch\'e's theorem and Cauchy's formula.

\medskip\noindent
\textit{Case 1: $\Phi'(0)\neq0$.}
Let $\psi_n$ be the local inverse of $\Phi_n(z)-\Phi_n(a_n)$,
defined on a fixed disk as above. Thus $\psi_n(0)=a_n$ and
$\psi_n'\to\psi'$ locally uniformly, with
$\psi'(0)=1/\Phi'(0)\neq0$. Fix a small $s>0$ in this common inverse
disk. Using $P_n(a_n)=0$ and integrating along $z=\psi_n(-t)$,
$0\leq t\leq s$, we obtain
\[
  P_n(\psi_n(-s))=-P_n'(a_n)
    \int_0^s e^{-mt}\psi_n'(-t)\,dt.
\]
After the change of variable $v=mt$, dominated convergence shows
\[
  m\int_0^s e^{-mt}\psi_n'(-t)\,dt\longrightarrow\psi'(0)\neq0.
\]
By~\eqref{eq:phase-identities}, this gives
$|P_n(\psi_n(-s))|^{1/n}\to1$. However,
$\Phi(\psi(-s))=-s$, so~\eqref{eq:origin-potential-bound} gives
$\limsup |P_n(\psi_n(-s))|^{1/n}\leq e^{-s}<1$.
This is a contradiction.

\medskip\noindent
\textit{Case 2: $\Phi'(0)=0$.}
Then $\int w\,d\nu(w)=0$, because
$\Phi'(0)=-\int\overline w\,d\nu(w)$. If $X=\Rea w$, we have
$-1\leq X\leq\gamma$ and $\int X\,d\nu=0$. The inequality
$(X+1)(\gamma-X)\geq0$ gives $\int X^2\,d\nu\leq\gamma$. It follows that
\[
  \Rea\int w^2\,d\nu(w)=2\int X^2\,d\nu-1\leq2\gamma-1<0.
\]
In particular, $\Phi''(0)=-\int\overline w^{\,2}\,d\nu(w)\neq0$.
Thus $\Phi'$ has a simple zero at $0$, and Rouch\'e's theorem gives
simple zeros $b_n\to0$ of $\Phi_n'$. Factor locally
\[
  \Phi_n(z)-\Phi_n(b_n)=(z-b_n)^2 H_n(z),
\]
where $H_n$ is holomorphic and converges locally uniformly to
$H(z)=\Phi(z)/z^2$ (with the removable value at zero).
  On a sufficiently small fixed disk,
$H(0)=\Phi''(0)/2\neq0$, so analytic square roots of $H_n$ may be
chosen convergently. The maps
$\chi_n(z)=(z-b_n)\sqrt{H_n(z)}$ then have inverse branches $\psi_n$
on a common fixed disk as above. In these coordinates
\[
  \Phi_n(\psi_n(v))=\Phi_n(b_n)+v^2,
  \qquad \psi_n'\longrightarrow\psi',\quad \psi'(0)\neq0.
\]
Integrate $P_n'$ along $z=\psi_n(it)$ for $-s\leq t\leq s$:
\[
  P_n(\psi_n(is))-P_n(\psi_n(-is))=
    iP_n'(b_n)\int_{-s}^s e^{-mt^2}\psi_n'(it)\,dt.
\]
The substitution $v=\sqrt m\,t$ gives
\[
  \sqrt m\int_{-s}^s e^{-mt^2}\psi_n'(it)\,dt
  \longrightarrow\sqrt\pi\,\psi'(0)\neq0.
\]
By~\eqref{eq:phase-identities}, the $n$th root of the modulus of the
difference of the two polynomial values converges to $1$.
But both endpoints converge to points at which $\Rea\Phi=-s^2$.
By~\eqref{eq:origin-potential-bound} and the triangle inequality, the
limsup of this $n$th root is at most $e^{-s^2}<1$. This is again
a contradiction.
\end{proof}

\begin{remark}
The first identity in~\eqref{eq:phase-identities} can
also be recovered from the factorization of $P'$
preceding Eq.~(18) in \cite{BorregoMorell2026}, by
normalizing the derivative at the origin and passing
to its holomorphic logarithm.
\end{remark}

\subsection{The endpoint $a=1$}

\begin{proposition}[Uniform linear gap at the unit circle]
\label{prop:boundary}
One has
\[
  \liminf_{a\uparrow1}\frac{1-r(a)}{1-a}>0.
\]
\end{proposition}

\begin{proof}
Suppose the displayed liminf were zero. We could then find
$P_n\in\mathcal P_n(a_n)$ with $a_n\uparrow1$ and
\begin{equation}
\label{eq:boundary-failure}
  h_n:=1-a_n\longrightarrow0,\qquad
  d_n:=1-\rho_{a_n}(P_n)=o(h_n).
\end{equation}
As before, we may take the degrees to infinity; otherwise the
fixed-degree estimate~\eqref{eq:fixed-degree-bound} already gives a
contradiction. Suppress the sequence index, write $m=n-1$, and write
$P(z)=(z-a)\prod_{j=1}^m(z-z_j)$. Denote the $m$ critical points by
$w_j$. All $O$-constants in the estimates below are independent of
the degree and of the counterexample sequence. Use the notation
\[
  M=\frac1m\sum_{j=1}^m w_j,\qquad
  V=\frac1m\sum_{j=1}^m |w_j|^2,\qquad
  W_2=\frac1m\sum_{j=1}^m w_j^2.
\]
Since $\rho_a(P)=1-d\to1$, Lemma~\ref{lem:positive-limit} implies
$V\to0$ (and $|M|\leq\sqrt V\to0$). We may suppose $V>0$, for if
$V=0$, then all critical points are at the origin, giving
$\rho_a(P)=a$ and $d=h$, contrary to~\eqref{eq:boundary-failure}.

\medskip\noindent
\textit{ An origin integral with a relative error bound.}
Put
\[
  q_j=\frac1{a-w_j},\qquad s_j=aq_j-1=\frac{w_j}{a-w_j},\qquad
  S=\frac1m\sum_{j=1}^m|s_j|.
\]
For large $n$, $|q_j|\leq2$ and $S\leq2\sqrt V\to0$. The integral
identity obtained from $P(a)=0$ is
\begin{equation}
\label{eq:J-definition}
  J:=-\frac{nP(0)}{aP'(a)}
   =n\int_0^1\prod_{j=1}^m((1-t)-ts_j)\,dt.
\end{equation}
Expansion into elementary symmetric polynomials, followed by the
beta integral, gives the exact formula
\begin{equation}
\label{eq:J-expansion}
  J=\sum_{k=0}^m(-1)^k\frac{e_k(s_1,\ldots,s_m)}{\binom{m}{k}}.
\end{equation}
Here $e_0=1$, and the normalization follows from
$n\int_0^1 t^k(1-t)^{m-k}dt=\binom{m}{k}^{-1}$.
By Maclaurin's inequality for the nonnegative numbers $|s_j|$,
$|e_k(s)|/\binom mk\leq S^k$. Thus the sum of the terms with $k\geq2$
has modulus at most $S^2/(1-S)=O(V)$. Furthermore,
\[
  \frac1m\sum s_j=\frac{M}{a}
  +\frac1m\sum_{j=1}^m\frac{w_j^2}{a(a-w_j)}
  =\frac{M}{a}+O(V).
\]
Consequently,
\begin{equation}
\label{eq:J-relative}
  J=1-\frac{M}{a}+O(V),\qquad
  \log|J|=O(|M|+V).
\end{equation}
In particular, $J\to1$, and $P(0)\neq0$ for large $n$.

This expansion is useful because its error contains no additive
term depending only on the degree; it remains valid even when $h$
is arbitrarily small in comparison with $1/n$.

\medskip\noindent
\textit{ Radial deficits and inverse-root moments.}
Since $|P'(a)|/n\geq(1-d)^m$,~\eqref{eq:J-definition} implies
$|P(0)|^{1/n}\to1$. For any fixed $0<r<1$, the factorization of
$P'$ and the arithmetic--geometric mean inequality give
\[
  \max_{|z|\leq r}|P'(z)|\leq n(r+\sqrt V)^m.
\]
Were there a zero $\lambda$ of $P$ with $|\lambda|\leq r$, integration
from $0$ to $\lambda$ would give
$|P(0)|\leq rn(r+\sqrt V)^m$, a contradiction for sufficiently large
$n$. Hence all zeros approach the unit circle uniformly; in particular,
they all have modulus at least $1/2$ for large $n$.

Let
\[
  T=-\frac1m\sum_{j=1}^m\log|z_j|\geq0,
  \qquad L=\frac1m\sum_{j=1}^m\log|a-w_j|.
\]
Taking absolute values in~\eqref{eq:J-definition} and using the
factorizations of $P(0)$ and $P'(a)$ yields
\begin{equation}
\label{eq:product-log}
  T+L=-\frac{\log|J|}{m}.
\end{equation}
Each logarithm in $L$ is bounded below by $\log(1-d)\geq-2d$;
therefore~\eqref{eq:J-relative} gives
\begin{equation}
\label{eq:T-L-bound}
  0\leq T\leq2d+C\frac{|M|+V}{m},
  \qquad L\leq C\frac{|M|+V}{m}.
\end{equation}

We next use the exact expressions
\[
  \frac{P'(0)}{P'(a)}=\prod_{j=1}^m(-s_j),\qquad
  \frac{P''(0)}{P'(a)}=\sum_{j=1}^m q_j\prod_{k\ne j}(-s_k).
\]
Maclaurin's inequality and~\eqref{eq:J-definition} therefore imply
\begin{equation}
\label{eq:derivative-origin}
  \left|\frac{P'(0)}{P(0)}\right|\leq CnS^m,
  \qquad
  \left|\frac{P''(0)}{P(0)}\right|\leq CnmS^{m-1}.
\end{equation}
Both right-hand sides are $o(V)$: indeed $S^2\leq4V$, $S\to0$, and
$m\to\infty$, so, for example,
$nmS^{m-1}/V\leq4nmS^{m-3}\to0$.
Write $\lambda_1,\ldots,\lambda_n$ for all the zeros of $P$, including
$a$. By logarithmic differentiation at the origin,
\begin{equation}
\label{eq:inverse-moments}
  \sum_{j=1}^n\lambda_j^{-1}=-\frac{P'(0)}{P(0)}=o(V),\qquad
  \sum_{j=1}^n\lambda_j^{-2}=
    \left(\frac{P'(0)}{P(0)}\right)^2-\frac{P''(0)}{P(0)}=o(V).
\end{equation}
For $1/2\leq|\lambda|\leq1$ and $k=1,2$ one has
\[
  |\lambda^{-k}-\overline\lambda^{\,k}|
  =\frac{1-|\lambda|^{2k}}{|\lambda|^k}
  \leq C_k(-\log|\lambda|).
\]
The total normalized radial deficit of all the zeros satisfies
\[
  -\frac1n\sum_{j=1}^n\log|\lambda_j|
  =\frac{mT-\log a}{n}
  \leq C\left(d+\frac{|M|+V+h}{m}\right),
\]
by~\eqref{eq:T-L-bound} and $-\log a=O(h)$.
Combining this with~\eqref{eq:inverse-moments} and the centroid
identity $M=n^{-1}\sum\lambda_j$ gives
\[
  |M|\leq C\left(d+\frac{|M|+V+h}{m}\right)+o(V/n).
\]
Absorbing the term $C|M|/m$ into the left side for large $n$ yields
\begin{equation}
\label{eq:mean-bound}
  |M|=O\!\left(d+\frac{V+h}{m}\right).
\end{equation}
Likewise, if $Z_2=n^{-1}\sum_{j=1}^n\lambda_j^2$, then
$|Z_2|=O(d+(V+h)/m)$. Comparing the first two elementary symmetric
coefficients of $P$ and $P'$ gives
$e_1(w)=mM$ and $e_2(w)=(n-2)e_2(\lambda)/n$. Since
$2e_2(\lambda)=n^2M^2-nZ_2$, we obtain the exact identity
\[
  mW_2=(mM)^2-2e_2(w)=M^2+(n-2)Z_2.
\]
As $|M|^2\leq V$, it follows that
\begin{equation}
\label{eq:second-moment-bound}
  |W_2|=O\!\left(d+\frac{V+h}{m}\right).
\end{equation}

\medskip\noindent
\textit{Contradiction from the second critical-point moment.}
Each critical point satisfies $|a-w_j|^2\geq(1-d)^2$. Averaging gives
\[
  h\leq1-a^2\leq V+2a|M|+2d.
\]
By~\eqref{eq:mean-bound}, $h=O(V+d)$. Since $d=o(h)$, we conclude
\begin{equation}
\label{eq:relative-smallness}
  h=O(V),\qquad d=o(V),\qquad M=o(V),\qquad W_2=o(V).
\end{equation}
For $\ell_j=\log|a-w_j|$, using $\ell_j\geq-2d$ and
\eqref{eq:T-L-bound} gives
\[
  \frac1m\sum_{j=1}^m|\ell_j|\leq L+4d=o(V).
\]
Since $|a-w_j|$ stays in $[1/2,2]$, the numbers $\ell_j$ are uniformly
bounded; in particular $m^{-1}\sum|\ell_j|^2=o(V)$.
Now the elementary distance identity gives
\[
  \Rea w_j=\frac{a^2+|w_j|^2-|a-w_j|^2}{2a}
          =\frac{|w_j|^2}{2a}+E_j,\qquad
  |E_j|\leq C(h+|\ell_j|).
\]
The last estimate follows from the mean value theorem applied to
$e^{2\ell_j}$ on a bounded interval. Since $|w_j|\leq1$,
\[
\begin{aligned}
  \frac1m\sum_{j=1}^m(\Rea w_j)^2
  &\leq \frac1{4a^2}\frac1m\sum |w_j|^4
       +O\!\left(hV+\frac1m\sum|\ell_j|+h^2+
                     \frac1m\sum|\ell_j|^2\right)\\
  &\leq \left(\frac14+o(1)\right)V.
\end{aligned}
\]
Here $hV=o(V)$ and $h^2=o(V)$ follow from~\eqref{eq:relative-smallness}.
It follows that
\[
  \Rea W_2=\frac2m\sum(\Rea w_j)^2-V
  \leq\left(-\frac12+o(1)\right)V.
\]
This contradicts $W_2=o(V)$ from~\eqref{eq:relative-smallness}.
\end{proof}

\begin{remark}
The preceding proof builds on the reciprocal critical-point
coordinates, the origin and centroid identities, and the use of
Maclaurin's inequality in the algebraic reduction established
in~\cite[proof of Theorem~1]{BorregoMorell2026}, particularly
equations~(18), (21)--(23) and the derivation of~(27).
The main additional ingredient is the exact beta-integral
expansion of $J$, which yields the degree-uniform relative
estimate $J=1-M/a+O(V)$. This refinement allows us to control
the radial deficits and the second critical-point moment even
when $1-a$ is arbitrarily small compared with $1/n$.
\end{remark}

\section{Proof of Theorem~\ref{thm:miller-positive}}
\label{sec:main-proof}
Define
\[
  c_*:=\inf_{\substack{n\geq2\\0<a<1}}
         \frac{1-r_n(a)}{a(1-a)}
      =\inf_{0<a<1}\frac{1-r(a)}{a(1-a)}.
\]
The Sendov theorem gives $c_*\geq0$. Suppose $c_*=0$. Choose admissible
monic polynomials of degrees $n_k$ with distinguished zeros $a_k$
such that
\[
  \frac{1-\rho_{a_k}(P_k)}{a_k(1-a_k)}\longrightarrow0.
\]
If the degrees remain bounded along a subsequence, we may take a
fixed degree $n$ and a limit $a_*$ of $a_k$. For $a_*<1$, the
strict interior Sendov theorem and continuity of $r_n$ imply a
strictly positive limiting absolute deficit. For $a_*=1$,
\eqref{eq:fixed-degree-bound} excludes the displayed convergence.
Hence, after taking a subsequence, the degrees tend to infinity.
We may also take $a_k\to a_*\in[0,1]$. The displayed convergence
implies $\rho_{a_k}(P_k)\to1$. If $0<a_*<1$, we contradict
Lemma~\ref{lem:positive-limit}. If $a_*=0$, it contradicts
Proposition~\ref{prop:origin}; if $a_*=1$, it contradicts
Proposition~\ref{prop:boundary}. All cases are impossible.
Thus $c_*>0$, and by its definition, the inequality of
Theorem~\ref{thm:miller-positive} holds with $c=c_*$ for $0<a<1$.
At the endpoints it follows from the usual Sendov bound.
\hfill$\square$

\medskip
The proof establishes the existence of a positive universal coefficient.
It is nonconstructive and does not determine the optimal coefficient
or settle Miller's more specific numerical prediction.

\begin{remark}
The large-degree part of Theorem~\ref{thm:miller-positive}
is independent of the recent resolution of Sendov's
conjecture. More precisely, there exist absolute constants
$c_0>0$ and $N\geq2$ such that
\[
    r_n(a)\leq1-c_0a(1-a),
    \qquad n\geq N,\quad 0\leq a\leq1.
\]
Indeed, Tao's theorem \cite{Tao2022} guarantees the
nonnegativity of the Sendov deficit for sufficiently
large degrees, and the preceding asymptotic arguments
exclude sequences of increasing degree for which the
normalized deficit tends to zero. The strict interior
Sendov theorem and the fixed-degree boundary estimates
are needed only to incorporate the remaining finitely
many degrees.
\end{remark}

\section*{AI Declaration}

The author acknowledges the use of ChatGPT (OpenAI, GPT-6.1 and GPT-6.2) for mathematical exploration, the development and examination of analytical arguments, and manuscript preparation.

The author directed the AI-assisted research process, critically reviewed the generated output, and assumes full responsibility for the mathematical results and the final content of the manuscript.

\bibliographystyle{amsplain}
\bibliography{miller}

\end{document}